\documentclass[10pt,a4paper]{article}
\usepackage[textwidth=140mm,textheight=222mm]{geometry}
\usepackage{amsmath,amssymb,amsthm,microtype}
\usepackage[hidelinks]{hyperref}
\newtheorem{theorem}{Theorem}[section]
\newtheorem{lemma}[theorem]{Lemma}
\newtheorem{corollary}[theorem]{Corollary}
\newtheorem{proposition}[theorem]{Proposition}
\theoremstyle{remark}

\newtheorem{example}[theorem]{Example}
\title{\large\bfseries Inverse divisor products and dual Diophantine approximation}
\author{\normalsize Jing Zhang and Yuan Li}
\date{}
\begin{document}
\maketitle
\begin{abstract}
Let $\mathcal T(N)$ be the least integer whose product of divisors
is divisible by $N$. For fixed positive weights on finitely many
primes we study the valuations of $\mathcal T(\prod_p p^{\lfloor Aw_p\rfloor})$.
A scalar equation gives their leading terms and identifies the
active constraints. When some active ratio is irrational, the sharp logarithmic
growth exponent of the total error, on the scale $t\sim\log_2\log A$,
is $W/(2W+1)$, where $W$ is the dual Diophantine exponent of a
rational basis of the ratios with the constant coordinate removed.
Our main result is a converse to the displacement bound obtained
from classical covering estimates. A power bound for even one
strictly active exponent forces a corresponding lower bound for
every nonzero dual linear form. We prove this by constructing
integer inputs for which a small linear form forces the minimizing
exponent away from its center. We also characterize the little-oh
bounds. At infinite dual type the exponent is $1/2$ and the error is $o(\sqrt t)$. Rational
ratios give eventual exact proportionality on the active coordinates.
We also determine the critical logarithmic correction for almost
every full-dimensional vector of ratios and the decay exponent of
the remainder in a comparison with the inverse divisor function.
For inputs formed from all powers of two fixed primes up to a
common cutoff, we obtain a power saving over the square-root bound.


\end{abstract}

\section{Introduction}\label{sec:intro}

Let $T(m)=\prod_{d\mid m}d$ be the product of the positive divisors of $m$,
and let $d(m)$ be the number of these divisors. The classical identity
\[
T(m)=m^{d(m)/2}
\]
makes the divisor-product map a natural setting for inverse divisibility
problems. Following S\'andor~\cite{San2004,Joz}, we consider
\[
\mathcal{T}(N)=\min\{m\ge1:N\mid T(m)\},\qquad
\mathcal{T}_*(N)=\max\{m\ge1:T(m)\mid N\}.
\]
For example, the least $m$ with $2^{11}\mid T(m)$ is $24$.
Its factor $3$ increases the divisor count enough to make it smaller
than the least admissible power of $2$. With several prescribed
primes, increasing the divisor count helps every constraint, whereas
increasing a prescribed exponent also helps its own constraint directly.
We determine how the resulting integer exponents track their real
minimizers.

\subsection*{Notation}
Throughout, $v_p(m)$ is the exponent of the prime $p$ in $m$, $\omega(m)$ is
the number of distinct prime factors of $m$, and $p_1<p_2<\cdots$ are the
primes.  All logarithms are natural, and $\log_2$ is the base-$2$
logarithm.  If $m=\prod_{i=1}^s q_i^{a_i}$, then
\begin{equation}\label{eq:valuation}
d(m)=\prod_{i=1}^s(a_i+1),\qquad
v_{q_i}(T(m))=\frac{a_i\,d(m)}{2}.
\end{equation}
The right-hand side is always an integer: if $d(m)$ is odd, then $m$ is a
square and every $a_i$ is even.

Write $\|u\|$ for the distance to the nearest integer and
$u_+=\max(u,0)$. Our scale comes from Ramanujan's superior highly
composite numbers~\cite{Ramanujan}. Put $h_j=\log(1+1/j)$ and
\[
 H(t)=\prod_{q\ {\rm prime}}q^{\#\{j\ge1:\log q\le t h_j\}},
 \qquad t=t(A)=\min\{s>0:d(H(s))\ge 2A\}.
\]
The product is finite and the jumps are locally finite. The integer $H(t)$ maximizes
$d(m)^t/m$, since increasing the exponent at $q$ from $j-1$ to
$j$ changes its logarithm by $t h_j-\log q$. We show below that
$t\sim\log_2\log A$. We use the exact parameter in the centers.

\subsection{Main theorem}
A natural family of inputs arises by imposing a common size
limit on prime powers. For a finite nonempty set $S$ of primes and $X\ge1$,
the least common multiple of all powers of primes in $S$ up to $X$ is
\[
 N_S(X)=\prod_{p\in S}p^{\lfloor\log X/\log p\rfloor}.
\]
For $q=\min S$ and $X=q^A$, the input exponents are
$\lfloor A\log q/\log p\rfloor$. Each ratio $\log q/\log p$ with
$p\ne q$ is irrational by unique factorization. Thus irrational
directions arise even when the only data are the primes and a
common cutoff. We shall also allow arbitrary fixed proportions,
which include successive powers of a fixed integer along a
subsequence when all proportions are rational.

Let $S$ be a fixed nonempty finite set of primes, $0<w_p\le1$, $\max_{p\in S} w_p=1$, and put
\[
 N_A=\prod_{p\in S}p^{\lfloor A w_p\rfloor},\qquad
 a_p^*=v_p(\mathcal T(N_A)),\qquad c_p=\log p.
\]
Here and below $A$ tends to infinity through positive integers. Determine
$\lambda>0$ and $z_p$ from the unrounded weights by
\begin{equation}\label{eq:lambda}
 \sum_{p\in S}(\lambda w_p c_p-1)_+=1,\qquad
 z_p=\max(1,\lambda w_pc_p).
\end{equation}
The sum is continuous and strictly increasing once positive.
Define
\[
 \beta_p=z_p-1,\quad J=\{p:\beta_p>0\},\quad s=|J|,\quad
 y_p=t z_p/c_p,\quad E_S=\sum_{p\in S}|a_p^*-y_p|.
\]
Thus $J$ consists of the strictly active primes. Since $\sum_p\beta_p=1$,
we may fix $p_0\in J$. Write
\[
 L=t\lambda w_{p_0},\qquad \rho_p=w_p/w_{p_0}\quad(p\in J),
 \qquad \Delta(n)=\max_{p\in J}\|n\rho_p\|.
\]
In particular $y_p=L\rho_p$ on $J$. Unless otherwise indicated, constants for fixed weights
may depend on $S$ and the fixed weights.

Choose $1,\theta_1,\ldots,\theta_r$ from the ratios $\rho_p$ as a
basis of their rational span, where
\[
 r=\dim_{\mathbb Q}\operatorname{span}_{\mathbb Q}
 \{\rho_p:p\in J\}-1.
\]
Fix $D\in\mathbb N$ such that each $D\rho_p$ is an integer
linear combination of $1,\theta_1,\ldots,\theta_r$. For $r\ge1$
write $\theta=(\theta_1,\ldots,\theta_r)$. For
$0\ne k\in\mathbb Z^r$ write
\[
 Q(k)=\max_i|k_i|,\quad \delta(k)=\|k\cdot\theta\|,\quad
 W=\limsup_{Q(k)\to\infty}\frac{\log(1/\delta(k))}{\log Q(k)}.
\]
Rational independence of $1,\theta_1,\ldots,\theta_r$ gives
$\delta(k)>0$. Comparing the fractional parts of $k\cdot\theta$
for $k\in\{0,\ldots,M\}^r$ in $M^r$ equal intervals gives $W\ge r$.
Put $g(v)=v/(2v+1)$ and $g(\infty)=1/2$.

For $r\ge1$ and $0<v<\infty$ define
\[
 \sigma_v=\liminf_{Q(k)\to\infty}Q(k)^v\delta(k),\qquad
 \eta_v=1/(2v+1).
\]
For $h>0$ we use $0^{-h}=\infty$ and $\infty^{-h}=0$.
Comparisons of extended nonnegative numbers mean inequalities
in both directions up to finite positive factors.

\begin{theorem}[Displacement and dual approximation]\label{th:dual}
If $r=0$, then $E_S=O(1)$ and $a_p^*=\rho_p a_{p_0}^*$ eventually
for every $p\in J$.
For $r\ge1$, every $p\in J$ and every finite $v>0$,
\begin{equation}\label{eq:quant}
 \limsup_{A\to\infty}\frac{|a_p^*-y_p|}{t^{g(v)}}
 \asymp \limsup_{A\to\infty}\frac{E_S}{t^{g(v)}}
 \asymp \sigma_v^{-\eta_v}.
\end{equation}
The comparison constants may depend on $v$ and the fixed data.
More precisely, the first limsup in~\eqref{eq:quant} is $\rho_p$
times the corresponding limsup for $p_0$.
When $r=s-1\ge1$, use the $s-1$ ratios indexed by
$J\setminus\{p_0\}$ as the coordinates of $\theta$.
On any compact set of positive normalized weights with the same
strictly active set $J$, the comparison constants can be chosen
uniformly over the weights satisfying this rank condition.
The limits are taken for each fixed weight vector, and the
thresholds in $A$ may depend on that vector.
For every fixed weight vector with $r\ge1$,
\[
 \limsup_{A\to\infty}\frac{\log(1+E_S)}{\log t}
 =\limsup_{A\to\infty}\frac{\log(1+|a_{p_0}^*-L|)}{\log t}
 =g(W).
\]
Always $E_S=o(\sqrt t)$, including when $W=\infty$.
For $r\ge1$ and every finite $v>0$ one has the equivalences
\begin{align*}
 E_S=O(t^{g(v)}) &\iff \inf_{k\ne0}Q(k)^v\delta(k)>0,\\
 E_S=o(t^{g(v)}) &\iff Q(k)^v\delta(k)\longrightarrow\infty
                      \quad (Q(k)\to\infty).
\end{align*}
Both equivalences remain valid with $|a_p^*-y_p|$ for any $p\in J$ in place of $E_S$.
\end{theorem}

Thus the logarithmic exponent does not in general give a bound with
a constant at the endpoint. Since $g$ is strictly increasing, the
formula for $E_S$ also gives the independence of $W$ from the basis
and the distinguished prime.

For the common cutoff above, $w_pc_p=\log q$ for every $p\in S$.
Thus all $s=|S|$ primes are strictly active, $\beta_p=1/s$ and
$y_p=(1+1/s)t/\log p$. If $s\ge2$ then $r\ge1$.
In particular, take $S=\{q,p\}$ with $q<p$, choose $p_0=q$, and put
$x_A=\mathcal T(N_S(q^A))$. Since $r=1$, Dirichlet's theorem
gives $\sigma_1\le1$. Hence for each $\ell\in\{q,p\}$,
\[
 \limsup_{A\to\infty}
 \frac{|v_\ell(x_A)-3t/(2\log\ell)|}{t^{1/3}}>0 .
\]
This limsup is finite if and only if there is
a uniform bound on the partial quotients of $\log q/\log p$, by the continued
fraction criterion for bad approximation.

Corollary~\ref{cor:cutoff} extends this conclusion to arbitrary
cutoffs and gives an unconditional upper bound for every pair.

For a second example, take $N_A=2^A3^{\lfloor\rho A\rfloor}$ with
$\log2/(2\log3)<\rho\le1$. Both primes are active and the center
is $3t(1,\rho)/(\log2+\rho\log3)$. At $\rho=1/2$ the first output
exponent eventually equals twice the second. At $\rho=1/\sqrt2$
the error is $O(t^{1/3})$ and reaches this order infinitely often.
For almost every $\rho$ in this interval the logarithmic exponent
is still $1/3$, but the error divided by $(t\log t)^{1/3}$ is
unbounded. See Theorems~\ref{th:almost} and~\ref{th:multi}.

\subsection{Background and method}
For the first-order size estimate one may take a primorial with
$\lceil\log_2(2A)\rceil$ primes, which eventually includes $S$.
The reverse bound follows from $2A\le d(x)\log_2 x$ for
$x=\mathcal T(N_A)$, Wigert's bound~\cite{Wigert}
and the prime number theorem. These estimates also yield
$\log d(x)\sim\log A$. Ramanujan's inequality
\cite[Section 5, (26)]{Ramanujan} then gives the first-order support
estimate. We obtain both from the more precise layer analysis in
Section~\ref{sec:new}. For the classical structure of highly composite
numbers see also Alaoglu and Erd\H{o}s~\cite{AlaogluErdos} and
Nicolas~\cite{Nicolas,Nicolas88,NicolasSurvey}.

Robin~\cite{Robin} formulates the search for ordinary highly composite
numbers as an integer optimization problem in the prime exponents.
Erd\H{o}s and Nicolas~\cite{EN} use the benefit method for records
of a nonmultiplicative function measuring the largest number of
divisors in an interval $(u/2,u]$. Their comparison
with $d(n)$ allows them to use superior highly composite numbers
even in that setting. Here the divisibility conditions couple the prescribed primes through
the divisor count. Separating the auxiliary primes by the classical
benefit method leaves the term
$-t\log\min_{p\in S}(a'_p/w_p)$ in the objective for the positive
prescribed exponents $a'_p$. Proposition~\ref{prop:dual} controls
the excess of this objective at the actual output vector. Near its real minimizer, displacement along
the active ratios has quadratic cost, while a discrepancy in those
ratios has linear cost. Lemma~\ref{lem:multiCost} makes this comparison
quantitative.

The two steps specific to the displacement problem are the
comparison at the actual minimizing vector in
Lemma~\ref{lem:multiCost} and the converse in
Section~\ref{sec:force}. Once the comparison is available, the upper
bound follows by balancing the two costs using classical transference.
This controls the time needed to approach an
arbitrary target on a torus. Here the center $L$ and the coefficient
of the quadratic cost both depend on the same integer input $A$.
A gap in the returns alone therefore gives no bound on the cost
of moving to a competing exponent. For the
converse, Lemma~\ref{lem:force} places a realizable center next to a
good return of the ratios, where a small dual linear form forces the
actual minimizing exponent away from its center. Assuming a power bound
for this displacement, a pigeonhole argument first gives a weak
lower bound for all dual linear forms. At each subsequent step
either a return occurs at the desired scale or the failure of the
covering hypothesis supplies a dual vector to which the previous
lower bound applies. This improves the exponent in finitely many steps.
As an application, Corollary~\ref{cor:remainder} relates the
remainder in the inverse divisor comparison to the same dual constant.

Nicolas~\cite[Section 9, p.~411]{Nicolas88} asks whether one can
construct a multiplicative function $f$ with $f(p^j)$ independent of
$p$ and close to $j+1$, such that
$\log(f(p^2)/f(p))/\log f(p)$ is a Liouville number and the count
of record values up to argument $x$ grows faster than every power
of $\log x$. In Theorem~\ref{th:dual} the divisor increments remain
$\log(1+1/j)$. Even when $W=\infty$, it is the input direction
that varies from one model to another. Our displacement estimate
does not resolve the record-counting question.
Appendix~\ref{sec:exact} collects elementary formulas and corrections
to~\cite{Joz}.

\section{Reduction to the prescribed primes and its applications}\label{sec:new}

Write $M(u)=\min\{m:d(m)\ge u\}$ for $u\ge1$.
For comparison, the exact divisor-count problem studied by
Brown~\cite{Brown} and Savvopoulou and Wedrychowicz~\cite{SW}
asks for $m_j=\min\{m:d(m)=j\}$. The threshold minimum satisfies
$M(u)=\min_{j\ge\lceil u\rceil}m_j$. For instance $M(5)=12$,
whereas $m_5=16$.

The main reduction in this section is Proposition~\ref{prop:dual}.
We first state two applications. The prescribed-exponent estimate
will localize the integer minimizer for the proof of
Theorem~\ref{th:dual}.

Throughout this section $S$ is fixed and nonempty,
$N=\prod_{p\in S}p^{a_p}$, $A=\max a_p\to\infty$,
$w_p=a_p/A$ and $c_p=\log p$. Zero weights are allowed.
In this section only, the weights are the actual proportions,
which may vary with $A$. The parameter $t=t(A)$ is as above.

\begin{proposition}[Prime-power comparison]\label{th:ratio}
For each fixed prime $p$, with $A=n$,
\[
 \frac{\mathcal T(p^n)}{M(2n)}
 =\sqrt p\left(\frac{e\log p}{4t}\right)^t
 (1+O_p(t^{-1})),\qquad
 v_p(\mathcal T(p^n))=\frac{2t}{\log p}+O_p(1).
\]
Moreover $t\sim(\log\log n)/\log 2$ and
$d(\mathcal T(p^n))\sim n\log p/t$.
\end{proposition}

The factor $2$ in the exponent arises because the contribution at $p$
is $a(a+1)$ instead of $a+1$. With several primes the extra factor
is shared according to a threshold determined by the input.

\begin{proposition}[Prescribed exponents]\label{th:weights}
Let $\lambda>0$ be the unique solution of
\[
 \sum_{p\in S}(\lambda w_pc_p-1)_+=1,
 \qquad z_p=\max\{1,\lambda w_pc_p\},
\]
where $u_+=\max(u,0)$. Uniformly in the weights, for $x=\mathcal T(N)$,
\[
 v_p(x)=\frac{t z_p}{c_p}+O_S(\sqrt t)\quad(p\in S),\qquad
 d(x)=\frac{2A}{t\lambda}(1+O_S(t^{-1/2})).
\]
Furthermore
\[
 \log\frac{x}{M(2A)}
 =-t\log(t\lambda)+t\sum_{p\in S}(z_p-1-\log z_p)+O_S(1).
\]
\end{proposition}

\begin{example}
Take $N=2^A3^{\lfloor\rho A\rfloor}$ with fixed $0<\rho\le1$.
If $\rho\le\log2/(2\log3)$, then $\lambda=2/\log2$ and
$z_3=1$. Above this threshold both primes are active for all
sufficiently large $A$, since $\log3<2\log2$, and
$\lambda=3/(\log2+w_3\log3)$. In this range
$v_3(x)/v_2(x)\to\rho$. Below the threshold the limit is
$\log2/(2\log3)$, independently of $\rho$.
\end{example}

\subsection{Adjusting the divisor count}
We use the classical quantitative prime number theorem
$\pi(u)=\operatorname{li}(u)+O_D(u/(\log u)^D)$ for every fixed $D>0$
(see~\cite{MV}). Put $Y=2^t$. Since $h_j\le 1/j$, there are $O(t)$
nonempty layers, and
\begin{equation}\label{eq:jump}
 \log d(H(t))=\sum_{j\ge1} h_j\pi(e^{t h_j})
 =h_1\pi(Y)+O(t e^{t h_2}).
\end{equation}
At a jump each layer contributes at most $h_j$, so that
$0\le\log d(H(t))-\log(2A)=O(\log t)$ at $t=t(A)$.
Consequently $Y\sim m\log m$ for $m=\log_2(2A)$ and
$t\sim(\log\log A)/\log 2$.

In Proposition~\ref{th:ratio} one can also use
$t_0=\log_2 p_{\lceil m\rceil}$ in place of $t$. Indeed
$|\pi(Y)-m|=O(tY^{h_2/h_1})$ by~\eqref{eq:jump}. The quantitative
prime number theorem gives $\gg Y/t^4$ primes on either side of
$Y$ within distance $Y/t^3$. Thus $t_0-t=O(t^{-3})$, and the
logarithm of the main ratio changes by $O_p(t^{-3}\log t)$.

Let $H_0$ be $H(t)$ with its factors in $S$ removed and put
$F_t(b)=\log b-t\log d(b)$. On integers supported outside $S$,
$H_0$ minimizes $F_t$: increasing the exponent at $q$ from $j-1$
to $j$ costs $\log q-t h_j$, increasing with $j$.

The excess $(F_t(b)-F_t(H_0))/t$ is precisely the contribution
of the auxiliary primes to Nicolas's benefit at $\varepsilon=1/t$;
compare \cite[Section 4, (5), (10)]{Nicolas88}. For ordinary highly
composite numbers the power saving in \cite[Section 5, (18)]{Nicolas88}
is relative to a preceding superior highly composite number. We need
to prescribe a signed change in the divisor count at the parameter
$t(A)$ while keeping the coordinates in $S$ separate.

Nicolas~\cite[proof of Theorem 1, pp.~120--123]{Nicolas} exchanges
primes near the first two thresholds $Y$ and $Y^{h_2/h_1}$.
He revisits the construction in \cite[Section 5, p.~407, (21)]{Nicolas88}.
It can also give the adjustment below. Indeed, with $\alpha=h_2/h_1$,
the bound $\|q\alpha\|\gg q^{-\kappa}$ of
\cite[Lemma 2]{Nicolas88} shows that the largest convergent denominator
$q\le H$ is $\gg H^{1/\kappa}$ by comparison with the next one.
The first $q$ multiples of $\alpha$ modulo one are within $1/q$
of a permuted $q$-grid, so their largest circular gap is $O(1/q)$.
For $H=t^C$ with $C$ sufficiently large, we can therefore approximate
$u$ from above within $t^{-B-1}$ by $i h_1+j h_2$ with signed
integers $|i|+|j|=O(H+\log t)$. Distinct primes on the required
sides of the two thresholds within logarithmic distance
$t^{-B-C-4}$ are available by the quantitative prime number theorem
and eventually avoid $S$. The cost is $O(t^{-B})$.
We give an alternative proof using finite differences at growing
layer indices, which avoids a linear-forms estimate.

\begin{lemma}\label{lem:tune}
For fixed $B,C>0$, $t\to\infty$ and $|u|\le C\log t$, there is an
integer $b$ supported outside $S$ with
\[
 0\le\log d(b)-\log d(H_0)-u\le t^{-B-1},\qquad
 0\le F_t(b)-F_t(H_0)=O_{B,C,S}(t^{-B}).
\]
\end{lemma}
\begin{proof}
Put $k=\lfloor\sqrt t\rfloor$ and choose a fixed integer $J>2B+2$.
For $0\le i\le J$ use the positive steps
\[
 g_i=\sum_{r=0}^i(-1)^r\binom ir h_{k+r}
 =\int_0^1\frac{i!\,ds}{\prod_{r=0}^i(k+s+r)}
 \asymp_J k^{-i-1}.
\]
The identity follows by successive subtraction starting with
$h_k=\int_0^1(k+s)^{-1}ds$. Starting at $u$, subtract an integer
multiple of $g_0$ by rounding the quotient down, then do the same
with the remainder for $g_1,\ldots,g_{J-1}$. Round up at the last
step. The resulting sum exceeds or equals $u$ by less than
$g_J\le t^{-B-1}$ for large $t$. The first coefficient is
$O(k\log t)$ in absolute value, the others are $O_J(k)$ by the
successive ratios. Expanding the steps therefore requires
$O_{J,C}(k\log t)$ signed changes of sizes $h_j$, $k\le j\le k+J$.

For each such $j$ choose distinct primes with logarithms in
$(t h_j,t h_j+\delta)$ for additions and
$(t h_j-\delta,t h_j)$ for removals, where $\delta=t^{-B-3}$.
Each interval contains $\gg \delta e^{t h_j}/\sqrt t$ primes by
the quantitative prime number theorem with $D>2B+8$, since
$t h_j\asymp\sqrt t$. These primes eventually avoid $S$.
Adjacent centers are separated by $t(h_j-h_{j+1})\asymp1$,
also for the two neighboring layers outside the range.
Thus an addition changes exponent $j-1$ to $j$ and a removal
changes $j$ to $j-1$. Each costs at most $\delta$ in $F_t$.
Summing proves both bounds.
\end{proof}

\subsection{Reduction to the prescribed coordinates}
For a vector of nonnegative integers $a=(a'_p)_{p\in S}$ set
\[
 R(a)=\min_{w_p>0}a'_p/w_p,\qquad
 G(a)=\sum_{p\in S}(c_pa'_p-t\log(a'_p+1))-t\log R(a).
\]
Use only $R(a)>0$. Write $G_0$ for the same expression with
$R$ replaced throughout by $1$, allowing all nonnegative vectors.
For clarity, $a'_p$ is an output exponent, distinct from the input $a_p$.

\begin{proposition}\label{prop:dual}
For every fixed $B>0$,
\[
 \log\frac{\mathcal T(N)}{M(2A)}
 =\min G-\min G_0+O_{S,B}(t^{-B}).
\]
At the actual output vector $a$ of $x=\mathcal T(N)$,
\[
 G(a)-\min G=O_{S,B}(t^{-B}),\qquad
 0\le\log\frac{d(x)R(a)}{2A}=O_{S,B}(t^{-B-1}).
\]
Moreover, for $b=x/\prod_{p\in S}p^{a'_p}$,
$0\le F_t(b)-F_t(H_0)=O_{S,B}(t^{-B})$.
\end{proposition}
\begin{proof}
For $x=b\prod_{p\in S}p^{a'_p}$ with $b$ supported outside $S$,
feasibility is $d(x)R(a)\ge2A$. We have the exact identity
\[
 \log x=t\log(2A)+F_t(b)+G(a)+t\log\frac{d(x)R(a)}{2A}.
\]
For $M(2A)$ the same holds with $R=1$. Thus replacing the middle
two terms by their minima and dropping the last gives lower bounds.

Both minima exist and their coordinates are $O_S(t)$.
Indeed, with $U=\max a'_p$ we have $R\le U$ for the weighted problem,
so either objective is bounded below by
$(\min c_p)U-(|S|+1)t\log(U+1)$.
For the weighted problem taking all coordinates $\lceil t\rceil$
gives $-(|S|+1)t\log t+O_S(t)$, forcing $U=O_S(t)$ by comparison.
For $G_0$ the coordinates minimize separately, with increments
$c_p-t h_j$. At a weighted minimum $R\ge1$.
Thus in either case
\[
 u=\log(2A)-\log d(H_0)-\sum_{p\in S}\log(a'_p+1)-\log R
 =O_S(\log t)
\]
by~\eqref{eq:jump} and the jump bound. Lemma~\ref{lem:tune} now
attains each lower bound within $O_{S,B}(t^{-B})$. All three
excess terms are nonnegative, proving the assertions.
\end{proof}

\begin{proof}[Proof of Proposition~\ref{th:weights}]
The defining sum is continuous, and strictly increasing once positive.
Writing $b_p=w_pc_p$, we have $1/\max b_p\le\lambda\le2/\max b_p$,
so $\lambda$ stays bounded above and away from zero. Put
$u_p=c_pa'_p/t$ and $r(u)=\min_{b_p>0}u_p/b_p$. With $K=-(|S|+1)t\log t+t\sum_{p\in S}\log c_p$, the scaled objective is given by
\[
 (G-K)/t=\sum_p(u_p-\log(u_p+c_p/t))-\log r(u).
\]
Here and below sums over $p$ are over $S$. For a minimizing vector
or the actual vector the preceding comparison gives $u_p=O_S(1)$.
The displayed expression is bounded above by comparison with
$a'_p=\lceil t\rceil$. Since $r(u)$ is bounded above as well,
each $u_p$ stays bounded away from zero for large $t$.
On this compact box the expression differs by $O_S(1/t)$ from
\[
 f(u)=\sum_p(u_p-\log u_p)-\log r(u).
\]
Its unique minimum is at $z=(z_p)$. Indeed $r(z)=\lambda$, and
$\beta_p=(\lambda b_p-1)_+$ sum to one. The maximum
$-\log r(u)=\max_{b_p>0}\log(b_p/u_p)$ dominates the average
with weights $\beta_p$, with equality at $z$. The resulting
lower bound for $f$ is minimized coordinatewise at $1+\beta_p=z_p$.
Its second derivatives $(1+\beta_p)/u_p^2$ are bounded below
on the box enlarged to contain $z$. Hence
$f(u)-f(z)\gg_S\sum_p(u_p-z_p)^2$.
Rounding $tz_p/c_p$ to integers changes $f$ by $O_S(1/t)$,
since $-\log r$ is a maximum of functions with uniformly bounded
derivatives there. Proposition~\ref{prop:dual} gives
$u_p=z_p+O_S(t^{-1/2})$, and $r(u)=\lambda(1+O_S(t^{-1/2}))$
by coordinatewise relative comparison. The assertion on $d(x)$ follows.
Finally $\min G=K+tf(z)+O_S(1)$, while
$\min G_0=K+t\log t+t|S|+O_S(1)$ by separate minimization.
Subtraction proves the formula.
\end{proof}

\begin{proof}[Proof of Proposition~\ref{th:ratio}]
Write $x=\mathcal T(p^n)$ and $c=\log p$. The two scalar objectives are
$g(a)=ca-t\log(a(a+1))$ and $g_0(a)=ca-t\log(a+1)$.
Their continuous minima occur respectively at
\[
 a_*=\frac tc-\frac12+\sqrt{(t/c)^2+1/4}
 =2t/c-1/2+O_p(t^{-1}),\qquad a_0=t/c-1.
\]
Rounding changes either minimum by $O_p(t^{-1})$ by Taylor's
theorem. On the range $a\asymp_p t$ both second derivatives are
$\asymp_p1/t$. Proposition~\ref{th:weights} places the actual exponent
in this range, so Proposition~\ref{prop:dual} with $B=2$ gives
$a=a_*+O_p(1)$ and $d(x)\sim nc/t$. Substitution gives
\[
 \min g-\min g_0=t(1-\log(4t/c))+c/2+O_p(t^{-1}),
\]
which proves the comparison after exponentiation.
\end{proof}

\subsection{Auxiliary exponents and the first correction to the support}
\begin{proposition}\label{th:layers}
Put $\alpha_j=h_j/\log2$ and
$R_j=\#\{q\notin S:v_q(x)\ge j\}$ for $x=\mathcal T(N)$.
For fixed $j\ge1$ and $D>0$,
\[
 R_j=\pi(Y^{\alpha_j})+O_{S,j,D}(Y^{\alpha_j}t^{-D}).
\]
In particular, with $m=\log_2(2A)$ and $\alpha=\log_2(3/2)$,
\[
 \omega(x)=m-(1+o(1))\frac{(m\log m)^\alpha}{\log m}.
\]
\end{proposition}
\begin{proof}
The proof of Proposition~\ref{prop:dual} gives
$F_t(b)-F_t(H_0)=O_{S,B}(t^{-B})$ for the actual auxiliary part.
This difference is the sum of $|\log q-t h_j|$ over all increments
where the choices differ. Thus for each layer discrepancies are
confined to $|\log q-t h_j|\le t^{-D}$ on taking $B>D$ and $t$
large. The quantitative prime number theorem proves the first claim,
allowing for the finitely many excluded primes.
Using $B=1$ also shows that no layer with $j>3t$ occurs for large
$t$, and $R_j\le 2e^{t h_3}$ for $j\ge3$. Hence
\[
 \log d(x)=h_1\omega(x)+h_2R_2+O_S(t e^{t h_3}+\log t).
\]
The prescribed coordinates contribute $O_S(\log t)$.
By Proposition~\ref{th:weights}, $\log d(x)=\log(2A)+O_S(\log t)$.
Now $R_2\sim Y^\alpha/(\alpha\log Y)$ and $Y\sim m\log m$,
giving the stated correction.
\end{proof}

\begin{corollary}
With the same notation,
$\log x=m(\log m+\log\log m-1+o(1))$.
\end{corollary}
\begin{proof}
By~\eqref{eq:jump}, $\pi(Y)=m+O(tY^\alpha)$.
Partial summation or the two-term expansion of $\operatorname{li}$
gives $Y=m(\log m+\log\log m-1+o(1))$.
The first layer differs in logarithmic size from
$\sum_{q\le Y}\log q$ by $O_S(Y/t^2)$ by the discrepancy interval
above with $D=3$. All higher auxiliary layers together contribute
$O(t^2Y^\alpha)$ and the prescribed exponents contribute $O_S(t)$.
The quantitative prime number theorem gives
$\sum_{q\le Y}\log q=Y+o(m)$, as required.
\end{proof}

\begin{corollary}\label{cor:first}
For $x=\mathcal T(N)$ we have
$\omega(x)\sim\log_2 A$ and $\log x\sim(\log_2 A)\log\log A$.
The prime divisors of $x$ eventually form an initial segment of the
primes, and both its largest prime divisor and $\log\operatorname{rad}(x)$
are asymptotic to $\log x$.
\end{corollary}
\begin{proof}
The first assertions follow from Proposition~\ref{th:layers} and its
corollary. Proposition~\ref{th:weights} implies that every prime in $S$
eventually divides $x$. Interchanging an absent smaller prime outside
$S$ with a larger auxiliary prime preserves the prescribed valuations
and divisor count while decreasing $x$. Thus the auxiliary primes
form an initial segment outside $S$, and their number tends to infinity.
Apply the prime number theorem to the resulting primorial.
\end{proof}

\section{Displacement of the prescribed exponents}\label{sec:dual}
We return to fixed positive weights and the notation of
Theorem~\ref{th:dual}. In particular, $\lambda$ and $y_p$ are
computed before the input exponents are rounded.

\begin{lemma}\label{lem:realize}
For real $u\to\infty$ there is an integer $A$ with $t(A)=u+o(1)$.
\end{lemma}
\begin{proof}
Take $A=d(H(u))/2$. For large $u$ there is a prime in
$(2^u/u,2^u]$ of exponent one in $H(u)$, so $A$ is integral.
For every fixed $\epsilon>0$ the prime number theorem gives a prime
in $(2^{u-\epsilon},2^u]$ eventually. Its first layer makes
$d(H(u-\epsilon))<d(H(u))$, proving the assertion.
\end{proof}

\subsection{The cost of rounding}
\begin{lemma}\label{lem:multiCost}
For every integer $n$ with $|n-L|\le\sqrt t$,
\[
 \frac{E_S^2}{t}+\max_{p\in J}|a_p^*-\rho_p a_{p_0}^*|
 \ll \frac{(n-L)^2+1}{t}+\Delta(n).
\]
\end{lemma}
\begin{proof}
The change from $w_p$ to $\lfloor A w_p\rfloor/A$ changes $\lambda$
by $O(1/A)$: all weights change by relative factors $1+O(1/A)$,
so monotonicity and inverse homogeneity bound the solution between
the corresponding rescalings. The centers therefore change by
$O(t/A)$. By Proposition~\ref{th:weights} the actual vector lies in
$\sum|i_p-y_p|\le C\sqrt t$. In this box replacing the rounded
weights in $G$ by $w_p$ costs $O(t/A)=o(1/t)$, since the minimum
of the normalized coordinates changes by a relative $O(1/A)$.

For real coordinates in the box put $\ell_p=\log(i_p/w_p)$.
The resulting objective is $P(i)+\mathcal D(i)+U(i)$, where
\begin{align*}
 P(i)&=\sum_p(c_pi_p-t\log i_p)-t\sum_p\beta_p\ell_p,\\
 \mathcal D(i)&=t\left(\sum_p\beta_p\ell_p-\min_{p\in S}\ell_p\right),
 &U(i)&=-t\sum_p\log(1+1/i_p).
\end{align*}
The gradient of $P$ vanishes at $y$, its diagonal Hessian entries
are $\asymp1/t$ and its mixed derivatives vanish. Writing
$e(i)=\sum_p|i_p-y_p|$, we have
$P(i)-P(y)\asymp e(i)^2/t$ and
$|U(i)-U(y)|\ll e(i)/t$. Since the positive $\beta_p$ sum to one,
\[
 \mathcal D(i)\ge t\min_{p\in J}\beta_p\,
 (\max_{p\in J}\ell_p-\min_{p\in J}\ell_p)
 \gg\max_{p\in J}|i_p-\rho_p i_{p_0}|.
\]
The last comparison uses $i_p/w_p\asymp t$.

For a trial vector take $i_p$ nearest to $n\rho_p$ on $J$.
Outside $J$ take
$i_p=\lceil\max\{y_p,w_p n/w_{p_0}\}\rceil$.
Since $y_p\ge w_p L/w_{p_0}$, this gives
$e(i)\ll |n-L|+1$, including at equality in the activity threshold.
Every normalized coordinate outside $J$ is at least $n/w_{p_0}$,
while on $J$ it differs from this number by $O(\Delta(n))$.
Thus $\mathcal D(i)\ll\Delta(n)$. Enlarge $C$ to include the trial vector.
Proposition~\ref{prop:dual} with $B=2$ bounds the actual objective
by the trial value plus $O(1/t)$. Absorbing the linear error at the
actual vector into half the quadratic lower bound and $O(1/t)$
proves the assertion.
\end{proof}

\begin{proof}[Proof of Theorem~\ref{th:dual} for $r=0$]
For $r=0$ take $n$ a nearest multiple of a common denominator
to $L$. Lemma~\ref{lem:multiCost} gives $E_S=O(1)$ and discrepancies
$O(1/t)$, which must vanish by the common denominator.
\end{proof}

\subsection{A covering estimate}
The next covering bound is a standard application of lattice
transference~\cite{Ban}. For a power bound under a Diophantine
hypothesis see Bourgain, Golse and Wennberg~\cite[Theorem D]{BGW}.
The finite-frequency estimate follows from Berti, Biasco and
Bolle~\cite[Theorems 4.1--4.2]{BBB} applied to the flow with
frequency $(1,\theta)$. Indeed, a tested frequency $(j,k)$ with
$k\ne0$ satisfies $|j+k\cdot\theta|\ge\delta(k)$, and the first
coordinate allows the time to be rounded to an integer. See also
Bounemoura~\cite[Theorem 1]{Bou} and Dumas and Fischler~\cite{DF}.
For the underlying duality between simultaneous approximation
by independent integer vectors and small linear forms see
Bounemoura and Fischler~\cite[Theorem 2.1]{BF}. We include a
lattice proof to track the constants.

\begin{lemma}\label{lem:trans}
Suppose $H,R\ge1$ and $H\delta(k)\ge1$ whenever $0<Q(k)<R$.
For any real $X$ there exists $n\in\mathbb Z$ such that
\[
 |n-X|\ll H,\qquad \Delta(n)\ll 1/R.
\]
The constants are independent of $H,R,X$.
\end{lemma}
\begin{proof}
We first recall a Euclidean lattice bound. If the shortest nonzero
vector of the dual of a full lattice $\Lambda\subset\mathbb R^d$
has length $\sigma$, every point lies within $C_d/\sigma$ of
$\Lambda$. In dimension one this follows from the spacing.
Otherwise take a shortest dual vector $u$. The image
$u\cdot\Lambda$ is $\mathbb Z$ by primitivity. Put
$\Lambda_0=\Lambda\cap u^\perp$ and choose $b\in\Lambda$ with
$u\cdot b=1$. Then $\Lambda=\Lambda_0\oplus\mathbb Z b$.
Each vector of the dual of $\Lambda_0$ in $u^\perp$ lifts to a
dual vector of $\Lambda$ by adding a multiple of $u$ to make its
pairing with $b$ integral. The added component can be taken of
length at most $\sigma/2$, so every nonzero projected dual vector
has length at least $\sqrt3\,\sigma/2$. Projecting to the nearest
hyperplane $u\cdot x=j$, $j\in\mathbb Z$, costs at most
$1/(2\sigma)$. Induction applied to the translate $jb+\Lambda_0$
in that hyperplane proves the bound.

Apply this to
\[
 \Lambda=\{(h/H,R(h\theta-m)): h\in\mathbb Z,\ m\in\mathbb Z^r\}.
\]
Its dual consists of $(H(j-k\cdot\theta),k/R)$ with integral
$j,k$. Each nonzero vector has length at least one by the hypothesis.
Approximate $(X/(DH),0,\ldots,0)$ by a lattice point.
Then $|h-X/D|\ll H$ and $\max_i\|h\theta_i\|\ll1/R$.
Take $n=Dh$ and use the fixed integer combinations for $D\rho_p$.
\end{proof}

\paragraph{Review of the classical covering criterion.}
To isolate the geometric part of the argument, let $F(e)$ be the
least integer $N\ge1$ such that every $x\in\mathbb R^r/\mathbb Z^r$
satisfies $\max_i\|h\theta_i-x_i\|\le e$ for some integer $|h|\le N$.
Put $\Psi(U)=\max_{0<Q(k)\le U}\delta(k)^{-1}$ for $U\ge1$.
For small $e>0$ the standard covering and obstruction arguments give
\[
 \tfrac14\Psi(1/(4re))\le F(e)\ll\Psi(C/e).
\]
Indeed, in the preceding lattice proof approximate $(0,Rx)$, with
$R=C/e$ and $H=\Psi(R)$. Taking $C$ sufficiently large gives the
upper bound. For the lower bound take a maximizing $k$ at $1/(4re)$
and choose $x$ with $k\cdot x=1/2\bmod 1$. Any admissible $h$ then
satisfies $|h|\delta(k)\ge1/2-rQ(k)e\ge1/4$. Consequently
\[
 \limsup_{e\downarrow0}e^v F(e)\asymp
 \limsup_{U\to\infty}U^{-v}\Psi(U)=\sigma_v^{-1}
 \qquad (v>0).
\]
The lower estimate uses a different frequency cutoff from the
upper estimate. No comparison of $\Psi$ at two fixed multiples of
its argument is required. For the equality take $U=Q(k)$ in one direction. In the other,
frequencies in a fixed bounded box contribute $o(1)$ after scaling,
and outside the box use $U^{-v}\le Q(k)^{-v}$ for $Q(k)\le U$.
The lower estimate here chooses its target freely. To obtain a
lower bound for the actual displacement we shall instead realize a
center near a suitable return in Lemma~\ref{lem:force}.

\begin{proof}[Upper bounds in Theorem~\ref{th:dual}]
For fixed $R$ take $H$ sufficiently large and fixed in
Lemma~\ref{lem:trans} with $X=L$. Applying Lemma~\ref{lem:multiCost}
to the resulting integer gives
$\limsup E_S^2/t\ll1/R$, proving the unconditional little-oh bound.
More generally, if $\delta(k)\ge c Q(k)^{-v}$ for $Q(k)\ge Q_0$,
choose
\[
 R=(c^2t)^{1/(2v+1)},\qquad H=R^v/c.
\]
For fixed $c>0$ the finitely many smaller $k$ satisfy the covering
condition eventually, and $H=o(\sqrt t)$. Hence
\begin{equation}\label{eq:dualupper}
 E_S^2/t+\max_{p\in J}|a_p^*-\rho_p a_{p_0}^*|
 \ll H^2/t+1/R=2/R.
\end{equation}
The implied constant is independent of $c$. For $0<c<\sigma_v$
we obtain $\limsup E_S/t^{g(v)}\ll c^{-\eta_v}$. Let $c$ tend
to $\sigma_v$, allowing infinity. At $\sigma_v=0$ the upper
bound in~\eqref{eq:quant} is automatic.
\end{proof}

\subsection{Forcing a large displacement}\label{sec:force}
A dual vector with small $\delta$ creates a long interval where
$\Delta$ cannot be small. We place this interval next to a good
return, at a scale where the cost of reaching the return is small.

\begin{lemma}\label{lem:force}
There are constants $\varepsilon>0$ and $K>0$ such that, for
$Q=Q(k)$ large and $\delta=\delta(k)$ sufficiently small, any integer
$n_0\ge KQ\delta^{-2}$ with $\Delta(n_0)\le\varepsilon/Q$
gives an input $A$ with
\[
 L=n_0+1/(4\delta)+o(1),\qquad
 |a_{p_0}^*-L|\ge 1/(16\delta),\qquad t\asymp n_0.
\]
\end{lemma}
\begin{proof}
Put $b=\lambda w_{p_0}$ and apply Lemma~\ref{lem:realize} with
$u=(n_0+1/(4\delta))/b$. Then $L=bt=n_0+1/(4\delta)+o(1)$.
Since $1/(n_0\delta)\le\delta/(KQ)$, we have $t\sim n_0/b$ and
\[
 \frac{(n_0-L)^2}{t}\ll\frac{1}{n_0\delta^2}\le\frac{1}{KQ}.
\]
Thus $|n_0-L|\le\sqrt t$ for large $Q$. Write $a=a_{p_0}^*$.
By integrality, $\|a\rho_p\|\le |a_p^*-\rho_p a|$ for $p\in J$.
Lemma~\ref{lem:multiCost} with $n=n_0$ therefore gives
\[
 \Delta(a)\ll (\delta^{-2}+1)/t+\varepsilon/Q
 \ll (K^{-1}+\varepsilon)/Q.
\]
Since every $\theta_i$ is an active ratio,
\[
 \|(a-n_0)k\cdot\theta\|
 \le rQ(\Delta(a)+\Delta(n_0))<1/8
\]
on choosing $\varepsilon$ small and $K$ large. But if
$|a-L|<1/(16\delta)$ then $(a-n_0)\delta$ lies between $1/8$
and $3/8$ for small $\delta$. Since $k\cdot\theta$ is an integer
plus or minus $\delta$, either sign gives
$\|(a-n_0)k\cdot\theta\|>1/8$, a contradiction.
\end{proof}

\begin{proof}[Completion of the proof of Theorem~\ref{th:dual}]
Write $a=a_{p_0}^*$. Fix $\varepsilon,K$ from
Lemma~\ref{lem:force} and let $C_0\ge1$ bound both implied constants
in Lemma~\ref{lem:trans}. For $Q$ large and $\delta$ small put
\[
 B=\lceil KQ\delta^{-2}\rceil,\quad X=3B/2,\quad
 H=B/(4C_0),\quad R=C_0Q/\varepsilon .
\]
If the covering hypothesis holds, we obtain $n_0\in[B,2B]$
with $\Delta(n_0)\le\varepsilon/Q$. Lemma~\ref{lem:force} then gives
\begin{equation}\label{eq:duallower}
 t\asymp Q\delta^{-2},\qquad |a-L|\gg\delta^{-1},\qquad
 \frac{|a-L|}{t^{g(v)}}\gg (Q^v\delta)^{-\eta_v}.
\end{equation}
Otherwise there is a nonzero $k'$ with
\begin{equation}\label{eq:descent}
 Q'=Q(k')<C_0Q/\varepsilon,\qquad
 \delta'=\delta(k')<4C_0/B\ll\delta^2/Q .
\end{equation}

Fix $v>0$ and write $\Gamma=\limsup_{A\to\infty}|a-L|/t^{g(v)}$.
To prove $\Gamma\gg\sigma_v^{-\eta_v}$ we may assume $\Gamma<\infty$.
Then $|a-L|\le(1+\Gamma)t^{g(v)}$ for every sufficiently large
input $A$. Each application of Lemma~\ref{lem:force} below has
$n_0\ge B$ and hence $t\gg B$, so this bound applies as $Q\to\infty$.

We first deduce a bound valid for every nonzero dual vector.
Put $M=\lceil C Q\rceil$ and partition $[0,1)^r$ into $M^r$
equal cubes. Among the fractional parts of $h\theta$ for
$0\le h\le BM^r$, some cube contains at least $B+1$ indices.
The difference $h'$ of the largest and smallest satisfies
$B\le h'\le BM^r$ and $\max_i\|h'\theta_i\|\le1/M$.
Taking $C$ large enough for the fixed integer combinations
representing $D\rho_p$, we get $n_0=Dh'$ with
$\Delta(n_0)\le\varepsilon/Q$ and $B\le n_0\ll BQ^r$.
By Lemma~\ref{lem:force}, for large $Q$ and small $\delta$,
\[
 \delta^{-1}\ll |a-L|\le(1+\Gamma)t^{g(v)}
 \ll (1+\Gamma)(Q^{r+1}\delta^{-2})^{g(v)}.
\]
Since $g(v)/(1-2g(v))=v$, this gives
$\delta\gg Q^{-(r+1)v}$. Decreasing the constant covers $\delta$
bounded away from zero and the finitely many small heights.

Suppose now that $\delta(k)\gg Q(k)^{-d}$ for all $k\ne0$, with
$d\ge v$. If the covering hypothesis holds, \eqref{eq:duallower}
and the finiteness of $\Gamma$ give $\delta\gg Q^{-v}$.
Otherwise \eqref{eq:descent} gives
\[
 Q^{-d}\ll (Q')^{-d}\ll\delta'\ll\delta^2/Q,
 \qquad\text{so}\qquad \delta\gg Q^{-(d-1)/2}.
\]
Thus we can replace $d$ by $\max\{v,(d-1)/2\}$ in the global bound.
At each step take the smaller of the two lower-bound constants
and decrease it if necessary to cover the exceptional range as above.
Starting with $d_0=(r+1)v$, induction gives
\[
 d_{j+1}=\max\{v,(d_j-1)/2\},\qquad
 d_j=\max\{v,\,2^{-j}((r+1)v+1)-1\}.
\]
Indeed, the second branch halves $d_j+1$ until the lower cutoff
$v$ is reached. For $2^j\ge r+1$ the second term in the formula
for $d_j$ is at most $v$. Thus at most $\lceil\log_2(r+1)\rceil$
steps suffice, and $\sigma_v>0$.

If $\sigma_v=\infty$ the lower bound is automatic. Otherwise take
$Q\to\infty$ with $Q^v\delta\to\sigma_v$. The second alternative
would give $Q^{-v}\ll\delta^2/Q\ll Q^{-2v-1}$, which is impossible
eventually. Hence~\eqref{eq:duallower} gives
$\Gamma\gg\sigma_v^{-\eta_v}$. Only the threshold for this last
application depends on the constants in the iteration.

By Lemma~\ref{lem:multiCost} with $n$ nearest to $L$,
$a_p^*-y_p=\rho_p(a-L)+O(1)$ on $J$. Thus each normalized
coordinate limsup equals $\rho_p$ times that for $a$.
This proves~\eqref{eq:quant}. In the full rank case take $D=1$.
On the stated compact sets the weights, $\lambda$ and positive
$\beta_p$ are bounded away from zero, so the box, Hessian and
penalty estimates in Lemma~\ref{lem:multiCost} are uniform.
The covering constant depends only on $r$, and the scale factor
$\lambda w_{p_0}$ stays bounded above and below. Hence the forcing
constants and all comparison factors can be fixed throughout
the set. The thresholds for taking limits may depend on the ratios.

Since each $\delta(k)>0$, positivity of $\sigma_v$ is equivalent
to positivity of the infimum over all nonzero vectors. The two
power criteria follow. For $v<W$ we have $\sigma_v=0$, while
for $v>W$ we have $\sigma_v=\infty$. Letting $v$ approach $W$
and using $E_S=o(\sqrt t)$ for the upper bound when $W=\infty$
proves the logarithmic assertions.
\end{proof}

\section{The remainder and the metric endpoint}\label{sec:metric}

The comparison used in Lemma~\ref{lem:multiCost} also bounds the
error in the minimum value. Applying Theorem~\ref{th:dual} gives
the following consequence.

\begin{corollary}\label{cor:remainder}
For all fixed positive weights,
\begin{align*}
 \log\frac{\mathcal T(N_A)}{M(2A)}
 &=-t\log(t\lambda)+t\sum_{p\in S}(z_p-1-\log z_p)\\
 &\quad+\sum_{p\in S}c_p(1-1/z_p)+\mathcal R_A,
\end{align*}
where $\mathcal R_A=o(1)$. If $r=0$, then $\mathcal R_A=O(1/t)$.
For $r\ge1$ and every finite $v>0$,
\begin{equation}\label{eq:quantrem}
 \limsup_{A\to\infty}t^{\eta_v}|\mathcal R_A|
 \asymp \sigma_v^{-2\eta_v}
\end{equation}
with the same uniformity as in Theorem~\ref{th:dual}.
In particular $\mathcal R_A=O(t^{-\eta_v})$ exactly when
$\sigma_v>0$, and $\mathcal R_A=o(t^{-\eta_v})$ exactly when
$\sigma_v=\infty$. With $\log0=-\infty$ and $1/(2\infty+1)=0$,
\[
 \limsup_{A\to\infty}\frac{\log|\mathcal R_A|}{\log t}
 =-\frac{1}{2W+1}.
\]
\end{corollary}
\begin{proof}
In Lemma~\ref{lem:multiCost}, $\mathcal D(y)=0$ since every active normalized
coordinate equals $t\lambda$ and the others are at least this large.
Also $U(y)=-\sum_p c_p/z_p+O(1/t)$ and
$\sum_p\beta_p\ell_p(y)=\log(t\lambda)$.
For $G_0$ the continuous minimum is at $t/c_p-1$ in each coordinate
and rounding costs $O(1/t)$. Thus
$\min G_0=\sum_p(t-t\log(t/c_p)-c_p)+O(1/t)$.
Subtracting this from $P(y)+U(y)$ gives the displayed expansion
up to $O(1/t)$ before the remainder. By Proposition~\ref{prop:dual}
and the quadratic lower bound and trial vector in the rounding lemma,
for some positive $C_1,C_2,C_3$ and every integer $|n-L|\le\sqrt t$,
\begin{equation}\label{eq:rembounds}
 C_1 E_S^2/t-C_2/t\le\mathcal R_A
 \le C_3\left(\frac{(n-L)^2+1}{t}+\Delta(n)\right).
\end{equation}
In particular the negative part is $O(1/t)$. For $r=0$ take $n$
a nearest multiple of $D$. Otherwise the fixed-$R$ trial in
Theorem~\ref{th:dual} gives $\mathcal R_A=o(1)$. For $0<c<\sigma_v$
use the trial in~\eqref{eq:dualupper}. The positive part is
$O(1/R)$, so the scaled limsup is $\ll c^{-2\eta_v}$.
Let $c$ tend to $\sigma_v$. At $\sigma_v=0$ no upper estimate
is needed. Multiplying the lower bound in~\eqref{eq:rembounds}
by $t^{\eta_v}$ gives $C_1(E_S/t^{g(v)})^2-o(1)$, proving
\eqref{eq:quantrem} by~\eqref{eq:quant}. The constants in
\eqref{eq:rembounds} are uniform on the same compact sets by the
box estimates above. Taking $v<W$ and, when possible, $v>W$
gives the logarithmic formula by passage to the limit, using
$\mathcal R_A=o(1)$ for the upper bound at $W=\infty$.
\end{proof}

\begin{theorem}[Critical logarithmic correction]\label{th:almost}
Let $r=s-1\ge1$. For Lebesgue almost every vector of the $r$
ratios other than $\rho_{p_0}=1$ in a full-dimensional open region
with the given active set, $W=r$. Put $\gamma=r/(2r+1)$ and
$\eta=1/(2r+1)$. Then
\[
 \limsup_{A\to\infty}
 \frac{|a_{p_0}^*-L|}{t^\gamma(\log t)^\eta}=\infty,\qquad
 E_S=o\bigl(t^\gamma(\log t)^{(1+\epsilon)\eta}\bigr)
 \quad(\epsilon>0).
\]
In particular the bound $E_S=O(t^\gamma)$ fails almost everywhere.
\end{theorem}
\begin{proof}
Use the monotone Khintchine--Groshev theorem for one linear form in
$r$ variables~\cite{BV,HY}. For $Q\ge3$ take
$\psi(Q)=Q^{-r}(\log Q)^{-a}$. The relevant series is
\[
 \sum_{Q\ge3} Q^{r-1}\psi(Q)=\sum_{Q\ge3}\frac{1}{Q(\log Q)^a}.
\]
For each rational $a>1$ we have $\delta(k)\ge\psi(Q)$ eventually
almost everywhere. For $a=1$ and every positive integer $m$,
$\delta(k)<\psi(Q)/m$ infinitely often almost everywhere.
Intersect these countably many full-measure sets, translating
unit cubes by integers as necessary, and exclude rational
dependencies. In particular $W=r$.

Take $1<a<1+\epsilon$ rational and put
\[
 R=t^{1/(2r+1)}(\log t)^{-2a/(2r+1)},\qquad
 H=R^r(\log R)^a.
\]
The hypothesis of Lemma~\ref{lem:trans} holds eventually, since the
finitely many exceptional frequencies have nonzero $\delta(k)$.
As $H=o(\sqrt t)$, Lemma~\ref{lem:multiCost} gives
$E_S^2/t\ll H^2/t+1/R\ll1/R$, proving the little-oh assertion.
For the reverse bound select $Q\to\infty$ with $Q^r\delta\log Q\to0$.
Then $\log(1/\delta)\sim r\log Q$ because $W=r$.
The alternative~\eqref{eq:descent} cannot occur infinitely often.
Indeed choose $r<u<2r+1$. Then $\delta'\gg (Q')^{-u}\gg Q^{-u}$
since $W=r$, whereas~\eqref{eq:descent} gives
$\delta'\ll Q^{-2r-1}$. Thus~\eqref{eq:duallower} applies,
$\log t\sim(2r+1)\log Q$ and
\[
 \frac{|a_{p_0}^*-L|}{t^\gamma(\log t)^\eta}
 \gg (Q^r\delta\log Q)^{-\eta}\longrightarrow\infty.
\]
\end{proof}

\section{Special families and uniformity}\label{sec:multi}
\subsection{Badly approximable ratios}
For $r>0$ we call $\theta=(\theta_1,\ldots,\theta_r)$ badly
approximable if some $\kappa>0$ satisfies
\begin{equation}\label{eq:ba}
 \max_i\|h\theta_i\|\ge\kappa |h|^{-1/r}
 \qquad(0\ne h\in\mathbb Z).
\end{equation}

\begin{theorem}\label{th:multi}
Suppose $r\ge1$ and \eqref{eq:ba} holds. Put
$\gamma=r/(2r+1)$ and $\eta=1/(2r+1)$. Then
\[
 E_S=O(t^\gamma),\qquad
 \max_{p\in J}|a_p^*-\rho_p a_{p_0}^*|=O(t^{-\eta}),
 \qquad 0<\limsup_{A\to\infty}\frac{|a_{p_0}^*-L|}{t^\gamma}<\infty.
\]
Moreover,
$\liminf_{A\to\infty}\sum_{p\in J}|a_p^*-y_p|=0$.
Also $\mathcal R_A=O(t^{-\eta})$.
In particular, for $s\ge2$ strictly active primes with a badly
approximable vector of $s-1$ ratios, the sharp exponent is
$(s-1)/(2s-1)$.
\end{theorem}
\begin{proof}
By the classical transference principle for bad approximation
\cite[Section 3.3]{German}, \eqref{eq:ba} implies
$\inf_{k\ne0}Q(k)^r\delta(k)>0$. Dirichlet's pigeonhole argument
gives infinitely many $k$ with $Q(k)^r\delta(k)\le1$.
Both endpoint equivalences in Theorem~\ref{th:dual} now apply at
$v=r$. The trial choice in \eqref{eq:dualupper} gives the
discrepancy estimate and, via \eqref{eq:rembounds}, the remainder bound.

For the liminf, place the fractional parts of
$0,\theta,\ldots,H^r\theta$ in $H^r$ equal cubes for integer $H$.
We obtain $1\le h\le H^r$ with $\max_i\|h\theta_i\|\le1/H$.
Such $h$ are unbounded by \eqref{eq:ba}. Thus $n=Dh$ satisfies
$\Delta(n)\ll n^{-1/r}$ along an unbounded sequence.
Realize $L=n+o(1)$ by Lemma~\ref{lem:realize}.
Lemma~\ref{lem:multiCost} gives
$\max_{p\in J}|a_p^*-\rho_p a_{p_0}^*|\ll t^{-1/r}$.
If $a_{p_0}^*\ne n$, applying \eqref{eq:ba} to their difference
forces $|a_{p_0}^*-n|\gg t$, contrary to the upper bound.
Thus $a_{p_0}^*=n$ and the active errors tend to zero.
Finally, a badly approximable vector of all $s-1$ nonconstant
coordinates must have full rational rank together with $1$:
if $0<r<s-1$ the same cube argument gives
$\Delta(n)\ll n^{-1/r}$, contradicting the lower bound with
exponent $1/(s-1)$. For $r=0$ multiples of $D$ have zero discrepancy.
\end{proof}

\subsection{Algebraic examples in every dimension}
\begin{proposition}\label{prop:algebraic}
For every set of $s\ge2$ primes there exist fixed weights making
all primes strictly active and giving sharp exponent $(s-1)/(2s-1)$.
\end{proposition}
\begin{proof}
The following algebraic construction is a special case of
Perron's theorem~\cite[Theorem 10]{German}. We give the short norm
argument to exhibit the freedom in choosing the weights.
Let $\xi=2^{1/s}$, of degree $s$ by Eisenstein's criterion, and
$r=s-1$. The vector $(\xi,\ldots,\xi^r)$ satisfies \eqref{eq:ba}.
Indeed, for a positive integer $h$ choose $m_i$ nearest to $h\xi^i$,
and put $B=\lceil h^{1/r}\rceil$. Two of the $(B+1)^r$ vectors in
$\{0,\ldots,B\}^r$ have equal dot products with $m$ modulo $h$.
Their nonzero difference $(b_i)$ gives
$b_0=-\sum b_i m_i/h\in\mathbb Z$, $|b_0|\ll B$.
The algebraic integer $u=b_0+\sum b_i\xi^i$ is nonzero and its
other $r$ conjugates have modulus $O(B)$. Its absolute norm is
at least one, whence
\[
 B^{-r}\ll |u|\le rB\max_i\|h\xi^i\|/h.
\]
This proves the claim since $B\asymp h^{1/r}$.
The same lower bound holds for $(d_i\xi^i)_{i=1}^r$ with fixed
positive rational $d_i$: choose an integer $K>0$ with all
$K/d_i$ integral and apply the bound at $Kh$.

Order the primes as $q_0<\cdots<q_r$ and take $w_{q_0}=1$.
Choose rational $d_i>0$ so that $w_{q_i}=d_i\xi^i$ is sufficiently
close to $\log q_0/\log q_i$ and less than one.
At the target weights all $w_p c_p$ coincide and $\beta_p=1/s$.
Continuity preserves strict activity, so Theorem~\ref{th:multi}
applies.
\end{proof}

\begin{example}
Put $\alpha=2^{1/3}/2$ and
$N_A=2^A3^{\lfloor\alpha A\rfloor}5^{\lfloor\alpha^2 A\rfloor}$.
The three products $w_pc_p$ lie between $0.63$ and $0.70$
(using $1.259<2^{1/3}<1.260$), so four times the smallest exceeds
their sum. Thus all three primes are strictly active. With
\[
 L=\frac{4t}{\log2+\alpha\log3+\alpha^2\log5},
\]
the exponent vector differs from $L(1,\alpha,\alpha^2)$ by
$O(t^{2/5})$ in each coordinate. The proof of
Proposition~\ref{prop:algebraic} applies with $d_1=1/2$, $d_2=1/4$.
The error at $2$ is $\gg t^{2/5}$ infinitely often, while
$|a_3^*-\alpha a_2^*|+|a_5^*-\alpha^2 a_2^*|=O(t^{-1/5})$.
\end{example}

\subsection{Two primes and varying ratios}\label{sec:sharp}
Take $N=2^A3^{\lfloor\rho A\rfloor}$, put $c=\log2$, $d=\log3$,
and write $a=v_2(\mathcal T(N))$, $b=v_3(\mathcal T(N))$.
Suppose $\rho$ belongs to a closed interval $I\subset(c/(2d),1]$.
Put
\[
 L=\frac{3t}{c+\rho d},\qquad E=|a-L|+|b-\rho L|.
\]
The replacement of $\lfloor\rho A\rfloor/A$ by $\rho$ changes the
centers by $O_I(t/A)$. Both prescribed coordinates are active, since
$d<2c$. We write $\|y\|$ for distance to the nearest integer.

For rational $\rho=u/v$ in lowest terms, Theorem~\ref{th:dual}
gives $vb=ua$ eventually. For irrational $\rho$ let $q_j$ be its
continued fraction denominators. By the best approximation
property of convergents~\cite{HardyWright},
$\min_{1\le h<q_{j+1}}\|h\rho\|=\|q_j\rho\|\asymp1/q_{j+1}$
for large $j$. Thus $W=\limsup_j\log q_{j+1}/\log q_j$ and
\[
 \limsup_{A\to\infty}\frac{\log(1+E)}{\log t}
 =\limsup_j\frac{\log q_{j+1}}{\log q_j+2\log q_{j+1}}.
\]
Bounded partial quotients give the sharp power $1/3$ by
Theorem~\ref{th:multi}. For $\rho=[0;1,2,3,\ldots]$ we instead
have $q_{j+1}/q_j\to\infty$ but $\log q_{j+1}/\log q_j\to1$
by the recurrence. Here $W=1$ and $q_j\|q_j\rho\|\to0$,
so the exponent is $1/3$ although $E$ is not $O(t^{1/3})$.

\begin{proposition}
If $I$ contains a left neighborhood of $1$, then
$\sup_{\rho\in I}E\asymp_I\sqrt t$.
\end{proposition}
\begin{proof}
The upper bound is Proposition~\ref{th:weights}. Lemma~\ref{lem:multiCost}
holds uniformly here: the weights and both positive multipliers
are bounded away from zero on $I$. Fix $K$ large, choose an integer
$k\sim K\sqrt t$ and solve
\[
 (1-\rho)L=k+1/2.
\]
The left side is continuous and strictly decreasing in $\rho$,
and $1-\rho\asymp_I K/\sqrt t$, so the solution belongs to $I$
for large $t$. If $|a-L|\le1/(4(1-\rho))$, then
$\|\rho a\|\ge1/4$. Take $n$ a nearest integer to $k/(1-\rho)$.
Then $|n-L|\le 1/(2(1-\rho))+1/2\le\sqrt t$ and
$\|\rho n\|\le(1-\rho)/2$. Lemma~\ref{lem:multiCost} bounds $|b-\rho a|$ by
$O_I(K^{-2}+K/\sqrt t)$, less than $1/4$ for large fixed $K$
and then large $t$. This forces $E\gg_I\sqrt t$ as required.
\end{proof}

\subsection{Prime powers with a common cutoff}\label{sec:cutoff}
Let $q<p$ be primes, $S=\{q,p\}$ and $\alpha=\log q/\log p$.
For real $X\ge q$ put $A=\lfloor\log X/\log q\rfloor$,
$t=t(A)$, $x(X)=\mathcal T(N_S(X))$ and
\[
 D_\ell(X)=v_\ell(x(X))-\frac{3t}{2\log\ell}
 \qquad(\ell\in S).
\]

\begin{corollary}\label{cor:cutoff}
For each $\ell\in S$ the quantity
\[
 \limsup_{X\to\infty}\frac{|D_\ell(X)|}{t^{1/3}}
\]
is positive, possibly infinite. It is finite precisely when $\alpha$
has bounded partial quotients. There is a constant $\gamma_{q,p}<1/2$
such that $D_\ell(X)=O_{q,p}(t^{\gamma_{q,p}})$.
For $q=2$ and $p=3$ one may take $\gamma_{2,3}=4117/9234$.
\end{corollary}
\begin{proof}
Write $\log X/\log q=A+\xi$, $0\le\xi<1$. The two input
exponents are $A$ and $\lfloor(A+\xi)\alpha\rfloor$.
The latter differs from $A\alpha$ by at most one. Thus the
maximum exponent is $A$, and the second normalized weight differs
from $\alpha$ by at most $1/A$, uniformly in $\xi$.
In Lemma~\ref{lem:multiCost} the rounding of the input is used
only through a relative error $O_{q,p}(1/A)$ in the weights.
Indeed, the changes in the centers and in the objective on the
localization box are $O_{q,p}(t/A)$, uniformly in $\xi$.
Hence the upper-bound proof of Theorem~\ref{th:dual} applies with
the fixed ratios $1,\alpha$ and these same centers for every $X$.
In particular, if $\|n\alpha\|\gg n^{-v}$ for all $n\ge1$ then
$D_\ell(X)=O(t^{g(v)})$. For the lower bounds we may restrict to
$X=q^A$. The assertion about the limsup follows from the two-prime
application in Section~\ref{sec:intro}.

For a positive integer $n$, let $m$ be nearest to $n\alpha$.
Unique factorization gives $q^np^{-m}\ne1$. By Matveev's
lower bound for linear forms in logarithms~\cite{Matveev},
applied to the fixed rational bases $q,p$ with
$\max(n,|m|)=n$, there exists $C=C(q,p)>0$ such that
$|q^np^{-m}-1|\gg_{q,p}n^{-C}$ for all sufficiently large $n$.
On the other hand, $|n\log q-m\log p|\le(\log p)/2$, so
\[
 |q^np^{-m}-1|\le\sqrt p\,\log p\,\|n\alpha\|.
\]
Decreasing the lower-bound constant for the finitely many small
$n$ gives the result with $\gamma_{q,p}=g(C)<1/2$.
For $2,3$ we use $\|n\log2/\log3\|\gg n^{-4.117}$
as stated in~\cite[Theorem 2.1]{FQQ}, which gives
$g(4.117)=4117/9234$.
\end{proof}

\section{Concluding remarks}

Theorem~\ref{th:dual} determines the upper growth exponent for
fixed weights. The exact value of the normalized limsup when finite and
positive, and the frequency of inputs attaining a given fraction
of this limsup, remain to be determined. For varying weights one
can also ask how the error changes as a constraint approaches the
boundary of the active set.

\appendix
\section{Exact formulas and corrections to earlier assertions}\label{sec:exact}
\subsection{The minimum}
For $N\ge2$ all primes dividing $N$ divide $\mathcal T(N)$.
The auxiliary exponents are nonincreasing on the remaining primes:
an inversion could be exchanged to preserve $d(m)$ and all
prescribed valuations while decreasing $m$.
\begin{theorem}\label{th:finite-formula}
Let $p$ be a prime, let $q_1<q_2<\cdots$ be the primes different from $p$,
let $n\ge1$, and put $M=\lfloor n\log_2 p\rfloor$.  For integers
$b_1,\dots,b_t\ge1$ write $D=(b_1+1)\cdots(b_t+1)$ (so $D=1$ if $t=0$) and
\[
\alpha(D)=\max\left\{1,\left\lceil\frac{\sqrt{1+8n/D}-1}{2}\right\rceil\right\}.
\]
Then
\begin{equation}\label{eq:finite-formula}
\mathcal{T}(p^n)=\min\bigl\{p^{\alpha(D)}q_1^{b_1}\cdots q_t^{b_t}\bigr\},
\end{equation}
the minimum being taken over $0\le t\le M-1$ and
$M\ge b_1\ge b_2\ge\cdots\ge b_t\ge1$.
\end{theorem}

\begin{proof}
Let $k=p^a\ell_1^{b_1}\cdots\ell_t^{b_t}$ with $a\ge1$, $b_i\ge1$ and
distinct primes $\ell_i\ne p$.  By~\eqref{eq:valuation},
$v_p(T(k))=a(a+1)D/2$, so $p^n\mid T(k)$ if and only if
$a(a+1)\ge 2n/D$, that is, $a\ge\alpha(D)$.  By the exchange argument above, the minimizer has auxiliary primes $q_1,\dots,q_t$ with
nonincreasing exponents.  Since $p^n\mid T(p^n)$, we have $\mathcal{T}(p^n)\le p^n$;
hence a minimizer $k$ satisfies $2^{t+1}\le k\le p^n$ and $2^{b_i}\le k\le p^n$,
which gives $t\le M-1$ and $b_i\le M$.
\end{proof}

\begin{example}\label{ex:auxiliary}
Auxiliary primes can lower the minimum substantially.  Since
$T(2^3\cdot3)=2^{12}3^4$ and $T(2^4\cdot 3)=2^{20}3^5$, we get
$\mathcal{T}(2^{11})\le 24$ and $\mathcal{T}(2^{20})\le48$, whereas the least pure powers
of $2$ admissible for these two problems are $2^5=32$ and $2^6=64$.
Similarly $T(2^2\cdot3^4)=2^{15}3^{30}$ gives $\mathcal{T}(3^{30})\le 324$.  In
fact $\mathcal{T}(2^{11})=24$, $\mathcal{T}(2^{20})=48$ and $\mathcal{T}(3^{30})=324$.
\end{example}

For $p$ prime and $r\ge1$ we have
\[
 \mathcal T(T(p^r))=p^r
 \iff r=1\quad\text{or}\quad(p=2,\ r\le6)
 \quad\text{or}\quad(p=3,\ r=2).
\]
Indeed, if $p\ge3$ and $r\ge3$, then $2p^{r-1}<p^r$ gives
valuation $r(r-1)\ge r(r+1)/2$ in its divisor product.
For $p=2$ and $r\ge7$ use $3\cdot2^{r-2}$, with valuation
$(r-1)(r-2)\ge r(r+1)/2$. For $p\ge5$ and $r=2$ use $4p<p^2$.
For $p=3,r=2$ neither $3$ nor $6$ suffices. For $2\le r\le6$
the maxima of $v_2(T(k))$ over $k<2^r$ are respectively
$1,3,6,12,20$ by direct enumeration, below the required thresholds.
The case $r=1$ follows from the prime support argument, which also
gives $\mathcal T(T(n))=n$ for squarefree $n$.

\subsection{The maximum}
For a prime power S\'andor~\cite[Theorem 10]{Joz} gives
$\mathcal T_*(p^n)=p^{\lfloor(\sqrt{1+8n}-1)/2\rfloor}$.
\begin{theorem}\label{th:max-general}
Let $N=\prod_{i=1}^s p_i^{a_i}$ with distinct primes $p_i$ and $a_i\ge1$.  For
$\mathbf r=(r_1,\dots,r_s)\in\mathbb Z_{\ge0}^s$ put
$D(\mathbf r)=\prod_{j=1}^s(r_j+1)$.  Then
\begin{equation}\label{eq:max-general}
\mathcal{T}_*(N)=\max\Bigl\{\prod_{i=1}^sp_i^{r_i}:\ r_iD(\mathbf r)\le2a_i\
(1\le i\le s)\Bigr\},
\end{equation}
and it suffices to take
$0\le r_i\le R_i:=\lfloor(\sqrt{1+8a_i}-1)/2\rfloor$.
\end{theorem}

\begin{proof}
If $T(k)\mid N$, then every prime divisor of $k$ divides $N$ by \eqref{eq:valuation}, so $k=\prod p_i^{r_i}$ with $r_i\ge0$, and
by~\eqref{eq:valuation} $T(k)\mid N$ if and only if $r_iD(\mathbf r)\le2a_i$
for all $i$.  Since $D(\mathbf r)\ge r_i+1$, feasibility implies
$r_i(r_i+1)\le2a_i$, that is, $r_i\le R_i$.
\end{proof}

For two primes, one may fix the exponent $j$ of $q$ in the
candidate for $\mathcal T_*(p^nq^m)$. Let
$B(u)=\lfloor(\sqrt{1+8u}-1)/2\rfloor$. Then $0\le j\le B(m)$.
For $j=0$ the largest exponent of $p$ is $B(n)$; for $j\ge1$ it is
$\min\{B(n/(j+1)),\lfloor2m/(j(j+1))\rfloor-1\}$ by
\eqref{eq:max-general}. In particular, for distinct primes $p,q$ and $n\ge1$,
\[
 \mathcal T_*(p^nq)=
 \max\{p^{\lfloor(\sqrt{1+8n}-1)/2\rfloor},q\}.
\]
A mixed support would force $v_q(T(k))\ge2$.
For composition with $T$, if $n=\prod p_i^{a_i}$ and $D=d(n)$,
the constraints in \eqref{eq:max-general} become
$r_iD(\mathbf r)\le a_i D$. They give the following classification.
\begin{theorem}\label{th:squarefree-max}
Let $p_1<\cdots<p_s$ be primes and $Q=p_1\cdots p_s$.  Then
$\mathcal{T}_*(T(Q))=Q$ if and only if $s\le2$, or $s=3$ and $p_1p_2>p_3$, or
$s=4$ and $p_1p_2p_3>p_4^2$.
\end{theorem}

\begin{proof}
Here $a_i=1$ and $D=2^s$, so the feasible vectors satisfy
\begin{equation}\label{eq:squarefree-feasible}
r_i\prod_{j=1}^s(r_j+1)\le2^s\qquad(1\le i\le s).
\end{equation}
If $s\ge5$, then $s(s+1)\le2^s$, so $p_s^s$ is feasible, and $p_s^s>Q$.

For $s\le2$, \eqref{eq:squarefree-feasible} forces $r_i\le1$, so
$\mathcal{T}_*(T(Q))=Q$.  For $s=3$, a coordinate $r_i\ge3$ is impossible since
$r_i(r_i+1)>8$; if $r_i=2$ the others vanish since $2\cdot3\cdot2>8$; all
other feasible vectors have coordinates at most $1$.  Hence
$\mathcal{T}_*(T(Q))=\max\{Q,p_3^2\}$, which equals $Q$ if and only if
$p_1p_2>p_3$ (equality is impossible).  For $s=4$, $r_i\ge4$ is impossible;
if $r_i=3$ the others vanish since $3\cdot4\cdot2>16$; if $r_i=2$ at most
one other coordinate is nonzero, and it equals $1$, since
$2\cdot3\cdot2\cdot2>16$ and $2\cdot3\cdot3>16$.  The candidates are
therefore bounded by $Q$, by $p_4^3$, or by $p_4^2p_3<p_4^3$, so
$\mathcal{T}_*(T(Q))=\max\{Q,p_4^3\}$.  This equals $Q$ if and only if
$p_1p_2p_3>p_4^2$ (equality is impossible by unique factorization).
\end{proof}

\subsection{Corrections to S\'andor}
Lemma 2 of~\cite{San2004} states that $T(a)\mid T(b)$ if and only
if $a\mid b$. In~\cite{Joz}, Lemma 2 states only the valid implication
$a\mid b\Rightarrow T(a)\mid T(b)$. Its proof also asserts the
converse, which is used in Theorem 3 of~\cite{Joz}. The converse fails since
$T(9)=27\mid1728=T(12)$ although $9\nmid12$.
Theorem 3 itself fails since $\mathcal T(T(125))=\mathcal T(5^6)=50$, by testing
the multiples of $5$ through $50$.
In Theorems 5 and 6 of~\cite{Joz} the respective formulas give $32$ for $2^{11}$
and $486$ for $3^{30}$, contradicted by Example~\ref{ex:auxiliary}.
The strict lower bound of Theorem 7 needs $n\ge2$ since both sides
are one at $n=1$. In Theorem 13 the nontriangular case fails, for
instance $\mathcal T_*(2^4\cdot3)=4$ rather than $3$.

\section*{Declaration}
The authors used artificial intelligence in this research.

\vfill
\noindent\begin{minipage}{\linewidth}
\small\noindent
\textsc{Jing Zhang}\\
Division of Computing, Mathematics and Technology, Governors State University, 1 University Parkway, University Park, IL 60484, USA\\
\nolinkurl{jzhang@govst.edu}

\medskip\noindent
\textsc{Yuan Li} (corresponding author)\\
Department of Mathematics, Winston-Salem State University, 601 S. Martin Luther King Jr. Drive, Winston-Salem, NC 27110, USA\\
\nolinkurl{liyu@wssu.edu}
\end{minipage}

\begingroup
\small
\begin{thebibliography}{99}
\setlength{\itemsep}{3pt plus 1pt minus 1pt}

\bibitem{AlaogluErdos}
L. Alaoglu, P. Erd\H{o}s, On highly composite and similar numbers,
\emph{Trans. Amer. Math. Soc.} \textbf{56} (1944) 448--469.

\bibitem{Ban}
W. Banaszczyk, New bounds in some transference theorems in the
geometry of numbers, \emph{Math. Ann.} \textbf{296} (1993), 625--635.

\bibitem{BV}
V. Beresnevich and S. Velani, Classical metric Diophantine approximation
revisited: the Khintchine--Groshev theorem,
\emph{Int. Math. Res. Not. IMRN} \textbf{2010} (2010), 69--86.

\bibitem{BBB}
M. Berti, L. Biasco and P. Bolle,
\href{https://doi.org/10.1016/S0021-7824(03)00032-1}{Drift in phase space:
a new variational mechanism with optimal diffusion time},
\emph{J. Math. Pures Appl. (9)} \textbf{82} (2003), 613--664.

\bibitem{Bou}
A. Bounemoura, Ergodization time for linear flows on tori via geometry
of numbers, \emph{Arch. Math. (Basel)} \textbf{106} (2016), 129--133.

\bibitem{BGW}
J. Bourgain, F. Golse and B. Wennberg,
\href{https://doi.org/10.1007/s002200050249}{On the distribution of free
path lengths for the periodic Lorentz gas},
\emph{Comm. Math. Phys.} \textbf{190} (1998), 491--508.

\bibitem{BF}
A. Bounemoura and S. Fischler,
\href{https://doi.org/10.1007/s00209-013-1174-5}{A Diophantine duality applied
to the KAM and Nekhoroshev theorems},
\emph{Math. Z.} \textbf{275} (2013), 1135--1167.

\bibitem{Brown}
R. Brown, \href{https://doi.org/10.1016/j.jnt.2005.04.004}{The minimal
number with a given number of divisors},
\emph{J. Number Theory} \textbf{116} (2006), 150--158.

\bibitem{DF}
H. S. Dumas and S. Fischler, Filling times for linear flow on the torus
with truncated Diophantine conditions: a brief review and new proof,
\emph{Qual. Theory Dyn. Syst.} \textbf{21} (2022), article 103.

\bibitem{EN}
P. Erd\H{o}s and J.-L. Nicolas,
\href{https://www.renyi.hu/~p_erdos/1976-16.pdf}{M\'ethodes probabilistes
et combinatoires en th\'eorie des nombres},
\emph{Bull. Sci. Math. (2)} \textbf{100} (1976), 301--320.

\bibitem{FQQ}
A. Fan, H. Queff\'elec and M. Queff\'elec,
\href{https://doi.org/10.4171/LEM/1040}{The Furstenberg set and its random version},
\emph{Enseign. Math.} (2) \textbf{70} (2024), 61--120.

\bibitem{German}
O. N. German, Geometry of Diophantine exponents,
\emph{Russian Math. Surveys} \textbf{78} (2023), 273--347.

\bibitem{HardyWright}
G.H. Hardy, E.M. Wright, \emph{An Introduction to the Theory of
Numbers}, sixth ed., Oxford University Press, Oxford, 2008.

\bibitem{HY}
M. Hussain and T. Yusupova, A note on the weighted Khintchine--Groshev
theorem, \emph{J. Th\'eor. Nombres Bordeaux} \textbf{26} (2014), 385--397.

\bibitem{Matveev}
E. M. Matveev, \href{https://doi.org/10.1070/IM2000v064n06ABEH000314}{An explicit
lower bound for a homogeneous rational linear form in the logarithms
of algebraic numbers. II}, \emph{Izv. Math.} \textbf{64} (2000), 1217--1269.

\bibitem{MV}
H. L. Montgomery, R. C. Vaughan, \emph{Multiplicative Number Theory I:
Classical Theory}, Cambridge University Press, Cambridge, 2007.

\bibitem{Nicolas}
J.-L. Nicolas, R\'epartition des nombres hautement compos\'es de Ramanujan,
\emph{Canad. J. Math.} \textbf{23} (1971) 116--130.

\bibitem{Nicolas88}
J.-L. Nicolas, \href{https://matwbn.icm.edu.pl/ksiazki/aa/aa49/aa4946.pdf}{Nombres hautement compos\'es},
\emph{Acta Arith.} \textbf{49} (1988), 395--412.


\bibitem{NicolasSurvey}
J.-L. Nicolas, On highly composite numbers, in \emph{Ramanujan Revisited},
Academic Press, Boston, 1988, 215--244.

\bibitem{Ramanujan}
S. Ramanujan, Highly composite numbers,
\emph{Proc. London Math. Soc. (2)} \textbf{14} (1915) 347--409.

\bibitem{Robin}
G. Robin, \href{https://doi.org/10.1051/ita/1983170302391}{M\'ethodes
d'optimisation pour un probl\`eme de th\'eorie des nombres},
\emph{RAIRO Inform. Th\'eor.} \textbf{17} (1983), 239--247.

\bibitem{San2004}
J. S\'andor, The product of divisors minimum and maximum functions,
\emph{RGMIA Research Report Collection} \textbf{7}(2) (2004), article 18, 11 pp.

\bibitem{Joz}
J. S\'andor, The product of divisors minimum and maximum functions,
\emph{Sci. Magna} \textbf{5}(3) (2009) 13--18.

\bibitem{SW}
A. K. Savvopoulou and C. M. Wedrychowicz,
\href{https://doi.org/10.1007/s11139-014-9572-9}{On the smallest
number with a given number of divisors},
\emph{Ramanujan J.} \textbf{37} (2015), 51--64.

\bibitem{Wigert}
S. Wigert, Sur l'ordre de grandeur du nombre des diviseurs d'un entier,
\emph{Ark. Mat. Astron. Fys.} \textbf{3}(18) (1907) 1--9.

\end{thebibliography}
\endgroup
\end{document}